\documentclass[a4paper]{amsart}

\newtheorem{theorem}{Theorem}[section]
\newtheorem{lemma}[theorem]{Lemma}
\newtheorem{proposition}[theorem]{Proposition}

\theoremstyle{definition}

\newtheorem{remark}[theorem]{Remark}

\numberwithin{equation}{section}

\newcommand{\R}{\mathbf{R}}
\newcommand{\eps}{\varepsilon}
\newcommand{\cE}{\mathcal{E}}

\begin{document}

\title[A note on boundary blow-up]{
A note on boundary blow-up for the subcritical\\
semilinear heat equation}

\author[K. Hisa]{Kotaro Hisa}
\address{Department of Applied Mathematics, Faculty of Science,
Fukuoka University,
8-19-1 Nanakuma, Jonan-ku, Fukuoka 814-0180, Japan}
\email{hisak@fukuoka-u.ac.jp}

\author[J. Takahashi]{Jin Takahashi}
\address{Department of Mathematical and Computing Science,
Institute of Science Tokyo,
2-12-1 Ookayama, Meguro-ku, Tokyo 152-8552, Japan}
\email{takahashi.j.cf61@m.isct.ac.jp}

\author[E. Zhanpeisov]{Erbol Zhanpeisov}
\address{Mathematical Institute, Graduate School of Science,
Tohoku University,
6-3 Aramaki Aza-Aoba, Aoba-ku, Sendai 980-8578, Japan}
\email{zhanpeisov.erbol.d6@tohoku.ac.jp}

\subjclass[2020]{Primary 35K58; Secondary 35B44, 35B33}
\keywords{Semilinear heat equation, boundary blow-up, blow-up set,
non-convex domain, sign-changing solution}

\begin{abstract}
We consider the Dirichlet problem for the semilinear heat equation
$u_t=\Delta u+|u|^{p-1}u$ in a uniformly $C^{2+\alpha}$ domain.
The domain may be non-convex and unbounded, and the solution may change
sign. In the Sobolev subcritical range $1<p<p_S$, we prove that a
finite-time blow-up solution cannot blow up at the boundary. 
If the domain is bounded, the blow-up set is therefore a compact
subset of the domain. 
The proof combines the type I estimate and quasi-monotonicity formula
of H.~Miura, J.~Takahashi and E.~Zhanpeisov (arXiv:2510.17229) with
a known weighted identity and a nondegeneracy theorem.
\end{abstract}

\maketitle

\section{Introduction}
We consider
\begin{equation}\label{eq:main}
\left\{
\begin{aligned}
    &u_t=\Delta u+|u|^{p-1}u
    &&\mbox{in }\Omega\times(0,T),\\
    &u=0
    &&\mbox{on }\partial\Omega\times(0,T),\\
    &u(\cdot,0)=u_0
    &&\mbox{in }\Omega,
\end{aligned}
\right.
\end{equation}
where $p>1$, $u_0\in L^\infty(\Omega)$ and $\Omega$ is a uniformly
$C^{2+\alpha}$ domain in $\R^n$, with $n\geq1$ and $0<\alpha<1$.
Neither convexity nor boundedness of $\Omega$ is assumed, and no sign
condition is imposed on $u$.
We put
\[
    p_S:=
    \begin{cases}
    \dfrac{n+2}{n-2},&n\geq3,\\[2mm]
    \infty,&n=1,2.
    \end{cases}
\]
Let $u$ be the classical solution of problem \eqref{eq:main}.
Throughout this note, we assume that its maximal existence time
$T$ is finite. Then it is known that
\[
    \lim_{t\to T}\|u(\cdot,t)\|_{L^\infty(\Omega)}=\infty.
\]
The blow-up behavior of solutions of  problem \eqref{eq:main} has been
studied extensively. We refer to \cite{QSbook2} for the local
theory and a survey of these results. The blow-up set is defined by
\begin{equation}\label{eq:blowupset}
\begin{aligned}
B(u_0):=\big\{x\in\overline\Omega:\;&\text{there exists }
(x_k,t_k)\subset\Omega\times(0,T)\text{ such that}\\
&x_k\to x,\quad t_k\to T,\quad |u(x_k,t_k)|\to\infty
\quad\text{as }k\to\infty\big\}.
\end{aligned}
\end{equation}

Boundary blow-up has been excluded under several additional assumptions.
For every $p>1$, Friedman and McLeod
\cite{FM85} proved the absence of boundary blow-up
for nonnegative solutions in bounded convex domains.
Giga and Kohn \cite{GK89} proved the same
conclusion for sign-changing solutions with $1<p<p_S$ in convex
domains, including unbounded ones.

For non-convex domains, the blow-up rate also plays a role.
The blow-up is of type I if
\[
    \sup_{0<t<T}(T-t)^\frac{1}{p-1}
    \|u(\cdot,t)\|_{L^\infty(\Omega)}<\infty.
\]
Otherwise, it is of type II.
Under this type I assumption, Ishige and Mizoguchi
\cite{IM03} proved the same conclusion for
nonnegative solutions in bounded smooth domains with
$1<p\leq p_S$.
These results did not settle the case of sign-changing solutions
in non-convex domains for $1<p<p_S$.
For every $p>1$, Fujishima and Ishige \cite{FI26} exclude boundary
blow-up for nonnegative type I solutions in possibly unbounded
uniformly $C^2$ domains.
Torebek \cite{T26} also excludes blow-up at a boundary point under a local type I bound for every $p>1$ in bounded smooth domains, without any sign condition. The proof below is independent of this result.

Recently, Miura and the second and third authors of this note \cite{MTZ25}
proved that, for $1<p<p_S$, the blow-up is always of type I,
even if $\Omega$ is non-convex and unbounded and $u$
changes sign.
In particular, this result gave an affirmative answer to
\cite[OP2.5, Appendix I]{QSbook2}.

In this note, for $1<p<p_S$, we give a short proof of the absence of
boundary blow-up which also applies to unbounded domains.
Since the blow-up is always of type I in this range,
we can use the type I estimate without imposing any
additional assumption on $u$.
We combine this estimate with the quasi-monotonicity
formula for the energy in non-convex domains in \cite{MTZ25},
the weighted identity in \cite{GK87}, and the boundary
nondegeneracy theorem in \cite{GK89}.

For $K\subset\Omega$, we write $K\subset\subset\Omega$
if $\overline K$ is a compact subset of $\Omega$.
Our main result is the following.
\begin{theorem}\label{th:main}
Assume $n\geq1$, $0<\alpha<1$, and $1<p<p_S$. Suppose that $\Omega$ is a
uniformly $C^{2+\alpha}$ domain in $\R^n$ and that
$u_0\in L^\infty(\Omega)$. If the classical solution $u$ of problem
\eqref{eq:main} has finite maximal existence time $T$, then
\[
    B(u_0)\cap\partial\Omega=\emptyset.
\]
If, in addition, $\Omega$ is bounded, then
$B(u_0)\subset\subset\Omega$.
\end{theorem}

The last conclusion answers the problem in
\cite[OP2.6, Appendix I]{QSbook2}.
On the other hand, for $n\geq7$ and $p=(n+1)/(n-3)>p_S$,
del Pino, Musso and Wei \cite{dPMW21} constructed positive type II
solutions with boundary blow-up in certain bounded smooth
non-convex domains.

If $\Omega$ is unbounded, Theorem \ref{th:main} does not exclude
blow-up points escaping to spatial infinity.
For example, let $1\leq m<n$ and let $D\subset\R^{n-m}$
be a bounded smooth domain. If $v$ is a blow-up solution of the
Dirichlet problem on $D$, then
$u(x',x'',t):=v(x',t)$, $(x',x'')\in D\times\R^m$,
has blow-up set $B(v_0)\times\R^m$.
However, if $u\geq0$ and $u_0\in L^q(\Omega)$ for some
$1\leq q<\infty$, the type I estimate and
\cite[Theorem 1.1]{FI14} exclude blow-up at spatial infinity.
Together with Theorem \ref{th:main}, this gives
$B(u_0)\subset\subset\Omega$ also when $\Omega$ is unbounded.
For examples of blow-up only at spatial infinity in $\R^n$,
see \cite{GU06}.

We briefly explain the proof. 
By the type I estimate, we can make the error term in the
quasi-monotonicity formula of \cite[Proposition 2.1]{MTZ25}
arbitrarily small.
Thus, even in non-convex domains, we can apply a small-energy
criterion similar to that in \cite[Theorem 3.5]{GK89}
(see Proposition~\ref{pro:smallenergy}).
As in \cite[Section 3]{IM03}, we show that the rescaled solution centered at a boundary point converges to a stationary solution in a half-space along a sequence
of times tending to infinity.
The weighted identity in
\cite[Proposition 4.2]{GK87} makes this limit zero.
Since the rescaled solution and its spatial gradient are uniformly bounded, we obtain by the dominated convergence theorem that the rescaled energy tends to zero along the same sequence.

Section 2 derives the energy estimate and proves the small-energy
criterion. Section 3 studies the boundary limit and proves
Theorem \ref{th:main}.

\section{Similarity variables and a small-energy criterion}
This section gives an energy estimate and a small-energy criterion.
We work under the assumptions of Theorem \ref{th:main}.
Put
\[
    \beta:=\frac1{p-1},\qquad
    \tau_0:=-\log T,\qquad
    \rho(\eta):=e^{-\frac{|\eta|^2}{4}}
    \quad(\eta\in\R^n).
\]
For a scaling center $\tilde x\in\overline\Omega$, $x\in\Omega$ and
$t\in(0,T)$, set
\begin{equation}\label{eq:backward}
\begin{aligned}
    \eta&:=(T-t)^{-\frac12}(x-\tilde x),
    \qquad \tau:=-\log(T-t),\\
    w_{\tilde x}(\eta,\tau)
    &:=(T-t)^\beta u(x,t)
      =e^{-\beta\tau}
      u\left(\tilde x+e^{-\frac\tau2}\eta,T-e^{-\tau}\right),\\
    \Omega_{\tilde x}(\tau)
    &:=e^{\frac\tau2}(\Omega-\tilde x).
\end{aligned}
\end{equation}
For a fixed scaling center, we write $w=w_{\tilde x}$ and
omit $(\eta,\tau)$ when no confusion arises. Then
\begin{equation}\label{eq:rescaled}
\left\{
\begin{aligned}
    w_\tau&=\Delta w-\frac\eta2\cdot\nabla w-\beta w+|w|^{p-1}w
    &&\mbox{in }\bigcup_{\tau>\tau_0}
          \bigl(\Omega_{\tilde x}(\tau)\times\{\tau\}\bigr),\\
    w&=0
    &&\mbox{on }\bigcup_{\tau>\tau_0}
          \bigl(\partial\Omega_{\tilde x}(\tau)\times\{\tau\}\bigr).
\end{aligned}
\right.
\end{equation}

Since $\Omega$ is a uniformly $C^{2+\alpha}$ domain, the derivatives
$\nabla u$, $\nabla^2u$ and $u_t$ are continuous and bounded on
$\overline\Omega\times[t_1,t_2]$ for every $0<t_1<t_2<T$.
By \cite{MTZ25},
\[
    M_1:=\sup_{0<t<T}(T-t)^\beta
         \|u(\cdot,t)\|_{L^\infty(\Omega)}<\infty.
\]
We write $\|\cdot\|_\infty:=\|\cdot\|_{L^\infty(\Omega)}$.
The Dirichlet gradient estimate in \cite[Theorem 5.1.11]{Lunardi},
applied to Duhamel's formula, gives $M\geq1$ such that
\begin{equation}\label{eq:typeIbound}
    (T-t)^\beta\|u(\cdot,t)\|_\infty
    +(T-t)^{\beta+\frac12}\|\nabla u(\cdot,t)\|_\infty
    \leq M\qquad(T/4\leq t<T).
\end{equation}
Here, $M$ depends on $n,p,\Omega,T,M_1$.
Consequently, for some $\tau_*>\tau_0$,
\begin{equation}\label{eq:derivativebound}
    |w_{\tilde x}|+|\nabla w_{\tilde x}|\leq M
    \quad\bigl(\eta\in\overline{\Omega_{\tilde x}(\tau)},
          \ \tau\geq\tau_*,\ \tilde x\in\overline\Omega\bigr).
\end{equation}
We use the weighted energy
\begin{equation}\label{eq:energy}
    \cE_{\tilde x}(\tau):=
    \int_{\Omega_{\tilde x}(\tau)}
    \left(\frac12|\nabla w_{\tilde x}|^2
    +\frac\beta2|w_{\tilde x}|^2
    -\frac1{p+1}|w_{\tilde x}|^{p+1}\right)\rho\,d\eta
\end{equation}
for $\tau>\tau_0$. We also use the estimate
\begin{equation}\label{eq:timeintegrability}
    \sup_{\tilde x\in\overline\Omega}
    \int_{\tau_*}^{\infty}\int_{\Omega_{\tilde x}(\sigma)}
    |(w_{\tilde x})_\tau(\eta,\sigma)|^2\rho(\eta)
    \,d\eta d\sigma<\infty
\end{equation}
from \cite[Lemma 3.3]{MTZ25}, after increasing $\tau_*$ if necessary.

Here and below, $C$ and $c$ denote positive constants
which may vary from line to line. Subscripts on these constants
indicate dependence only on the listed parameters.
Combining \cite[Proposition 2.1]{MTZ25} with
\eqref{eq:typeIbound} gives the following estimate.

\begin{lemma}\label{lem:quasi}
Let $1<p<p_S$. For every $\eps>0$, there exists
$\tau_\eps\geq\tau_*$, depending only on
$n,p,\Omega,T,M_1,\eps$, such that
\begin{equation}\label{eq:quasi}
    \cE_b(\tau)\leq\cE_b(\sigma)+\eps
    \qquad
    (b\in\overline\Omega,\ \tau\geq\sigma\geq\tau_\eps).
\end{equation}
\end{lemma}

\begin{proof}
As seen in the proof of that proposition, its estimate holds for
every $0<\delta\leq\delta_0$, where
$\delta_0>0$ depends only on $n,p,\Omega,T$.
We take $\delta_0^2<T/4$ and put
$I_\delta=(T/2-\delta^2,T-\delta^2)$.
Since $I_\delta\subset(T/4,T)$ and $T-t\geq\delta^2$ on
$I_\delta$, \eqref{eq:typeIbound} yields
\begin{align*}
    \cE_b(\tau)
    &\leq\cE_b(\sigma)
       +\widetilde C\delta^{4\beta+3}
          \|\nabla u\|_{L^\infty(\Omega\times I_\delta)}^2
       +\widetilde C\delta^{4\beta+1}
          \|u\|_{L^\infty(\Omega\times I_\delta)}^2\\
    &\leq\cE_b(\sigma)+CM^2\delta
\end{align*}
for $b\in\overline\Omega$ and
$\tau\geq\sigma\geq-\log\delta^2$, where
$\widetilde C,C>0$ depend only on $n,p,\Omega$.
Choose $0<\delta\leq\delta_0$ so that $CM^2\delta\leq\eps$
and set $\tau_\eps=\max\{\tau_*,-\log\delta^2\}$.
Then \eqref{eq:quasi} holds.
\end{proof}

\begin{remark}
The energy estimate of \cite[Proposition 2.1]{MTZ25} holds for
every $p>1$. Thus, Lemma \ref{lem:quasi} also holds for every
$p>1$ if $u$ satisfies the type I bound.
\end{remark}

Using \eqref{eq:quasi}, we prove the following criterion for
sign-changing solutions in possibly non-convex and unbounded domains.
The main step is to obtain uniform smallness of $w_b(0,\tau)$
for scaling centers $b\in\Omega$ near a boundary point
$a\in\partial\Omega$ and all sufficiently large $\tau$.

\begin{proposition}\label{pro:smallenergy}
Suppose that $a\in\partial\Omega$ and that
$\cE_a(\tau_j)\to0$ as $j\to\infty$ for some sequence
$\tau_j>\tau_0$ with $\tau_j\to\infty$. Then $a\notin B(u_0)$.
\end{proposition}

\begin{proof}
Fix $\eps>0$, to be chosen sufficiently small below.
Choose $j$ such that $\tau_j\geq\tau_\eps$ and
$|\cE_a(\tau_j)|<\eps$.
For $r>0$ and $x\in\R^n$, we write
$B_r(x):=\{y\in\R^n:|y-x|<r\}$ for the open ball
and $|B_r(x)|$ for its Lebesgue measure.
By continuity of $b\mapsto \cE_b(\tau_j)$, choose $r_j>0$ such that
\[
    |\cE_b(\tau_j)-\cE_a(\tau_j)|<\eps
    \qquad(b\in\overline\Omega\cap B_{r_j}(a)).
\]
It follows from \eqref{eq:quasi} that
\[
    \cE_b(\tau)
    \leq \cE_b(\tau_j) + \eps
    \leq |\cE_b(\tau_j) - \cE_a(\tau_j)|
    + |\cE_a(\tau_j)| +\eps
    \leq 
    3\eps
    \qquad(\tau\geq\tau_j,\ b\in\overline\Omega\cap B_{r_j}(a)).
\]

Fix such a scaling center $b$ and write
$h_b(\tau)=\int_{\Omega_b(\tau)}w_b^2\rho\,d\eta$
for $\tau\geq\tau_j$.
The $L^2$ identity \cite[(3.2)]{MTZ25} gives
\[
    h_b'(\tau)+4\cE_b(\tau)
      =\frac{2(p-1)}{p+1}
        \int_{\Omega_b(\tau)}|w_b|^{p+1}\rho\,d\eta.
\]
H\"older's inequality gives a constant $c_{n,p}>0$ such that
\[
    h_b'(\tau)\geq c_{n,p}h_b(\tau)^\frac{p+1}{2}-12\eps.
\]
Since $h_b$ is bounded on $[\tau_j,\infty)$ by
\eqref{eq:derivativebound}, it cannot exceed
$(24\eps/c_{n,p})^{2/(p+1)}$ at any $\tau\geq\tau_j$.
Otherwise, once this level is exceeded,
$h_b'\geq(c_{n,p}/2)h_b^{(p+1)/2}$ would hold for all later times
and force finite-time blow-up. Hence,
\[
    \sup_{\tau\geq\tau_j}h_b(\tau)
      \leq C_{n,p}\eps^\frac{2}{p+1}.
\]

We next derive a lower bound for $h_b$.
For $b\in\Omega\cap B_{r_j}(a)$ and $\tau\geq\tau_j$,
put $A=|w_b(0,\tau)|$ and
$d=\operatorname{dist}(0,\partial\Omega_b(\tau))$.
The mean value theorem and \eqref{eq:derivativebound} give
$A\leq Md$. If $A>0$, then
$B_{A/(2M)}(0)\subset\Omega_b(\tau)$.
The same argument gives
\[
    |w_b(\eta,\tau)|
    \geq |w_b(0,\tau)|-M|\eta|
    \geq \frac{A}{2}
    \qquad \left(\eta\in B_\frac{A}{2M}(0)\right).
\]
Since $A/M\leq1$ by \eqref{eq:derivativebound}, we obtain
\begin{align*}
    h_b(\tau)
    &\geq\frac{A^2}{4}
      \exp\left(-\frac{A^2}{16M^2}\right)
      \bigl|B_{\frac{A}{2M}}(0)\bigr|
    \geq c_nM^{-n}A^{n+2}.
\end{align*}
Consequently,
\[
    \sup_{\substack{b\in\Omega\cap B_{r_j}(a)\\\tau\geq\tau_j}}
       |w_b(0,\tau)|
      \leq C\eps^\frac{2}{(p+1)(n+2)},
\]
where $C$ depends only on $n,p,M$.
Choose $\eps$ so that this upper bound is below the constant
in \cite[Theorem 2.5]{GK89}, and take
$0<r<\min\{r_j,e^{-\tau_j/2},1\}$.
The hypothesis of that theorem then holds on
$(\Omega\cap B_r(a))\times[T-r^2,T)$, and $a\notin B(u_0)$.
\end{proof}

\section{Proof of the main theorem}
In this section, we use limits of time shifts of $w_a$,
with $a\in\partial\Omega$, to find a
sequence along which the energy tends to zero, and then prove
Theorem \ref{th:main}.
The compactness argument follows \cite[Section 3]{IM03}.
The type I and time-integral estimates in
\cite[Theorem 1.1 and Lemma 3.3]{MTZ25} apply also to
sign-changing solutions in possibly non-convex and possibly
unbounded domains.
We use \cite[Proposition 4.2]{GK87} to identify the half-space limit and \eqref{eq:derivativebound} to pass to the rescaled energy $\cE_a$.

\begin{proof}[Proof of Theorem \ref{th:main}]
Fix $a\in\partial\Omega$. After a translation and a rotation, assume
that $a=0$ and the tangent half-space is
$\R^n_+:=\{\eta\in\R^n:\eta_n>0\}$.
Choose $\tau_j>\tau_0$ with $\tau_j\to\infty$ as $j\to\infty$
and put
\[
    w_j(\eta,\tau):=w_a(\eta,\tau_j+\tau),
    \qquad \eta\in\Omega_a(\tau_j+\tau),\quad \tau>\tau_0-\tau_j.
\]
Since $\partial\Omega$ is of class $C^{2+\alpha}$,
$\Omega_a(\tau_j+\tau)$ converges locally to the tangent
half-space $\R^n_+$ as $j\to\infty$, uniformly for $\tau$
in bounded intervals.
By \eqref{eq:derivativebound} and the standard interior
and boundary parabolic estimates
(see \cite[Theorems 48.1 and 48.2]{QSbook2}),
after flattening the rescaled boundary, we can take
a subsequence, still denoted by $w_j$, such that
\[
    w_j\to\tilde w
    \quad\mbox{in }C^{2,1}_{\rm loc}(\R^n_+\times\R)
    \quad\mbox{as }j\to\infty.
\]
The convergence is also locally uniform up to the boundary in flattened coordinates. The limit is bounded and classical up to
the boundary, with zero Dirichlet data.

For any compact $K\subset \R^n_+$ and $R>0$,
\eqref{eq:timeintegrability} gives,
for large $j$,
\begin{align*}
    &\int_{-R}^{R}\int_K
      |(w_j)_\tau(\eta,\sigma)|^2\rho(\eta)\,d\eta d\sigma\\
    &\qquad\leq
    \int_{\tau_j-R}^{\infty}\int_{\Omega_a(\sigma)}
    |(w_a)_\tau(\eta,\sigma)|^2\rho\,d\eta d\sigma
    \to0\quad\mbox{as }j\to\infty.
\end{align*}
Hence, $\tilde w_\tau=0$. Passing to the limit in \eqref{eq:rescaled},
we obtain
\[
    \Delta \tilde w-\frac{\eta}{2}\cdot\nabla \tilde w
    -\beta \tilde w+|\tilde w|^{p-1}\tilde w=0
    \quad\mbox{in }\R^n_+,\qquad \tilde w=0\quad\mbox{on }\partial \R^n_+.
\]
Since $\eta\cdot\nu=0$ on $\partial\R^n_+$, where $\nu$
is the exterior unit normal, the stationary case of
\cite[Proposition 4.2]{GK87} gives
\[
    \int_{\R^n_+}|\nabla\tilde w|^2\rho
    \left(\frac{n+2-(n-2)p}{2}
          +\frac{p-1}{4}|\eta|^2\right)d\eta=0.
\]
Since $p<p_S$, we obtain $\nabla\tilde w=0$, and the zero
boundary value gives $\tilde w=0$.

We now show that $\cE_a(\tau_j)\to0$ as $j\to\infty$.
Extend the integrand in $\cE_a(\tau_j)$ by zero outside
$\Omega_a(\tau_j)$. 
The local convergence of the domains,
$w_j(\cdot,0)$ and $\nabla w_j(\cdot,0)$
implies that this integrand tends to zero
almost everywhere in $\R^n$ as $j\to\infty$.
Its absolute value is bounded by $C\rho$ by
\eqref{eq:derivativebound}. Dominated convergence on $\R^n$
therefore gives $\cE_a(\tau_j)\to0$ as $j\to\infty$.
Proposition \ref{pro:smallenergy} now implies $a\notin B(u_0)$.
Since $a\in\partial\Omega$ is arbitrary, there is no boundary blow-up.
Finally, $B(u_0)$ is closed in $\overline\Omega$.
If $\Omega$ is bounded, this gives $B(u_0)\subset\subset\Omega$.
\end{proof}

\section*{Acknowledgments}
The first author was supported in part by Fukuoka University (Grant No. GW2606).
The second author was supported in part by JSPS KAKENHI
Grant Numbers 22KK0035, 23K12998 and 23K22402.
The third author was supported in part by JSPS KAKENHI
Grant Numbers 22KK0035, 23K13005 and 25KJ0013.

\section*{AI Usage Disclosure}
ChatGPT (OpenAI) was used to assist with the preparation and revision
of this manuscript, including discussions of mathematical arguments
and checks of calculations. The authors are responsible for the final content of the note.


\begin{thebibliography}{10}

\bibitem{dPMW21}
M. del Pino, M. Musso, J. Wei,
Geometry driven type II higher dimensional blow-up for the critical
heat equation.
J. Funct. Anal. 280 (2021), no. 1, Paper No. 108788, 49 pp.

\bibitem{FM85}
A. Friedman, B. McLeod,
Blow-up of positive solutions of semilinear heat equations.
Indiana Univ. Math. J. 34 (1985), no. 2, 425--447.

\bibitem{FI14}
Y. Fujishima, K. Ishige,
Blow-up set for type I blowing up solutions for a semilinear heat
equation.
Ann. Inst. H. Poincar\'e C Anal. Non Lin\'eaire
31 (2014), no. 2, 231--247.

\bibitem{FI26}
Y. Fujishima, K. Ishige,
Nonexistence of boundary blow-up for nonnegative type I solutions
of a semilinear heat equation, preprint, arXiv:2612.23597v1, 2026.

\bibitem{GK87}
Y. Giga, R. V. Kohn,
Characterizing blowup using similarity variables.
Indiana Univ. Math. J. 36 (1987), no. 1, 1--40.

\bibitem{GK89}
Y. Giga, R. V. Kohn,
Nondegeneracy of blowup for semilinear heat equations.
Comm. Pure Appl. Math. 42 (1989), no. 6, 845--884.

\bibitem{GU06}
Y. Giga, N. Umeda,
On blow-up at space infinity for semilinear heat equations.
J. Math. Anal. Appl. 316 (2006), no. 2, 538--555.

\bibitem{IM03}
K. Ishige, N. Mizoguchi,
Blow-up behavior for semilinear heat equations with boundary conditions.
Differential Integral Equations 16 (2003), no. 6, 663--690.

\bibitem{Lunardi}
A. Lunardi,
Analytic semigroups and optimal regularity in parabolic problems.
2013 reprint of the 1995 original.
Modern Birkh\"auser Classics.
Birkh\"auser/Springer Basel AG, Basel, 1995.

\bibitem{MTZ25}
H. Miura, J. Takahashi, E. Zhanpeisov,
Blow-up rate for the subcritical semilinear heat equation in non-convex
domains, preprint, arXiv:2510.17229v2.

\bibitem{QSbook2}
P. Quittner, Ph. Souplet,
Superlinear parabolic problems.
Blow-up, global existence and steady states.
Second edition. Birkh\"auser Advanced Texts: Basler Lehrb\"ucher.
Birkh\"auser/Springer, Cham, 2019.

\bibitem{T26}
B. T. Torebek,
Absence of type I boundary blow-up for semilinear heat equations in
general domains, preprint, 2026.

\end{thebibliography}
\end{document}